\documentclass[11pt,a4paper]{article}

\usepackage[T1]{fontenc}
\usepackage[utf8]{inputenc}
\usepackage{lmodern}
\usepackage{microtype}
\usepackage{amsmath,amssymb,amsthm,mathtools}
\usepackage[margin=3cm]{geometry}
\usepackage{enumitem}
\usepackage{aliascnt}
\usepackage[hidelinks,hypertexnames=false]{hyperref}
\usepackage[nameinlink,capitalise,noabbrev]{cleveref}
\hypersetup{pdftitle={One Incorrect Guess: Hat-Guessing Games on Arbitrary Linear Orders},
  pdfauthor={Dániel Hegedűs}}

\setlist{nosep}
\allowdisplaybreaks
\usepackage[style=numeric,sorting=none]{biblatex}
\newtheoremstyle{mytheorem}
  {3pt}
  {3pt}
  {\itshape}
  {}
  {\bfseries}
  {.}
  { }
  {}

\newtheoremstyle{mydef}
  {3pt}
  {3pt}
  {\normalfont}
  {}
  {\bfseries}
  {.}
  { }
  {}

\theoremstyle{mytheorem}

\newtheorem{Th}{Theorem}[section]
\newtheorem{Lemma}[Th]{Lemma}
\newtheorem{Prop}[Th]{Proposition}
\newtheorem{Cor}[Th]{Corollary}

\theoremstyle{mydef}

\newtheorem{Def}[Th]{Definition}

\newtheorem{Rem}[Th]{Remark}
\newtheorem{Prob}[Th]{Problem}

\crefformat{Th}{#2Theorem~#1#3}
\crefformat{Lemma}{#2Lemma~#1#3}
\crefformat{Prop}{#2Proposition~#1#3}
\crefformat{Def}{#2Definition~#1#3}
\crefformat{Cor}{#2Corollary~#1#3}
\crefformat{Rem}{#2Remark~#1#3}

\newcounter{proofstep}
\crefformat{proofstep}{#2Step~#1#3}
\newcommand{\proofstep}[2]{%
    \noindent\refstepcounter{proofstep}\label{#1}%
    \textbf{Step~\theproofstep. #2}\par\nopagebreak%
}

\DeclareMathOperator{\supp}{supp}
\newcommand{\F}{\mathbb F}
\newcommand{\N}{\mathbb N}
\newcommand{\R}{\mathbb R}
\newcommand{\ind}{\mathbf 1}

\title{\textbf{One Incorrect Guess: Hat-Guessing Games on Arbitrary Linear Orders}}
\author{Dániel Hegedűs\thanks{Leipzig University; Max Planck Institute for Mathematics in the Sciences, Leipzig; Eötvös Loránd University, Budapest. Email: \texttt{daniel.hegedus@mis.mpg.de}}}
\date{}

\begin{document}

\maketitle

\begin{abstract}
A prisoner stands at each point of a nonempty linearly ordered set. Each prisoner sees the hats to the right and hears the guesses to the left. Even on $[0,1]$, a fixed strategy can admit several compatible guess sequences for the same hats. We prove that, for any set of at least two colours, the prisoners can choose their rules so that every hat assignment admits a unique compatible guess sequence and at most one guess is incorrect. This settles a conjecture of Hegedűs and Kovács for subsets of the real line.

If there is a first prisoner, every strategy attaining this bound makes all later prisoners guess correctly. If there is no first prisoner, we can arrange that exactly one guess is incorrect on every assignment and that its possible positions form any prescribed coinitial set. The main ingredient is a linear extension of finite summation whose values on the initial segments of a sequence determine the sequence.
\end{abstract}



\section{Introduction}

In the usual finite hat-guessing game, the prisoners stand in a line wearing red or blue hats. The first prisoner uses his guess to announce the parity of the number of red hats ahead. The second prisoner sees every hat counted except his own. He can therefore deduce its colour. Each later prisoner can do the same by counting both the hats still visible and the colours correctly guessed since the first announcement. Now put a prisoner at every point of $[0,1]$. There is still a first prisoner who can give a hint, but there is no second prisoner with whom to begin the induction.

The following problem was posed in joint work with Benedek Kovács \cite[Problem~2.1]{HegedusKovacs2026}.

\begin{Prob} \label{prob:one-way}
Let $S$ be a nonempty subset of the real line, called the \textit{standing set}, and let $C$ be a possibly infinite set of at least two colours. One prisoner stands at each point of $S$. The prisoners know $S$ and $C$, and can agree on a strategy before their hats are assigned. The prisoner at $t$ sees the hats of all prisoners standing at positions greater than $t$ and hears the guesses of all those standing at positions less than $t$. Each prisoner must guess the colour of his own hat. The guesses are the only communication allowed. Determine the least cardinal $\lambda$ for which the prisoners can guarantee at most $\lambda$ incorrect guesses.
\end{Prob}

The rules of the game make sense on any linearly ordered set, since the order alone determines whose hats a prisoner sees and whose guesses he hears. We shall therefore allow the standing set $S$ to be an arbitrary nonempty linearly ordered set, unless stated otherwise.

\begin{Def} \label{def:play}
Let $\mathbf{c}=(c_t)_{t\in S}$ be a hat sequence and $\mathbf{g}=(g_t)_{t\in S}$ a proposed guess sequence. The information available to the prisoner at $t$ is the \emph{mixed sequence} $\mathbf{m}^t$ on $S\setminus\{t\}$, with entry $g_s$ for $s<t$ and $c_s$ for $s>t$. A \emph{strategy} consists of one function $F_t:C^{S\setminus\{t\}}\to C$ for each $t\in S$. We say that $\mathbf{g}$ is \emph{compatible} with $\mathbf{c}$ if $g_t=F_t(\mathbf{m}^t)$ for every $t\in S$. A strategy \emph{guarantees at most $\lambda$ incorrect guesses} if every hat sequence has a unique compatible guess sequence and that guess sequence has at most $\lambda$ incorrect guesses.
\end{Def}

On a well-ordered standing set, transfinite recursion gives a unique compatible guess sequence for every strategy. On $[0,1]$, however, a parity strategy can admit two compatible guess sequences for the same hats. In the example of \cite[Theorem~1.5]{HegedusKovacs2026}, every prisoner after the first guesses correctly in one sequence and incorrectly in the other.

Existence can also fail. For some strategies, changing just one hat leaves the prisoners with no compatible play, even though the original hat assignment admitted a unique play in which everyone guessed correctly. These two phenomena explain why \cref{def:play} requires both existence and uniqueness.

\begin{Th} \label{thm:perfect-or-none}
Let $S$ be a nonempty linearly ordered set and let $C$ be a set of at least two colours. Then $S$ has no first element if and only if there exists a strategy with the following property.

Fix any prisoner and assign hats to all the other prisoners arbitrarily. There is exactly one colour for the remaining hat for which a compatible guess sequence exists. For this colour, the compatible guess sequence is unique and every prisoner guesses correctly.
\end{Th}

The classical game on the natural numbers is treated in the book of Hardin and Taylor \cite{HardinTaylor2013}. Glivický obtained the one-error bound for all well-ordered standing sets and arbitrary colour sets by giving the colour set an abelian group structure and having the first prisoner announce a checksum of the hats ahead as his own guess \cite{Glivicky2018}. Shizuma gives conditions on visibility and hearing under which a single initial speaker suffices in games with ordinal-indexed rounds \cite{Shizuma2025}.

Hegedűs and Kovács \cite{HegedusKovacs2026} proved the one-error bound for two colours on backwards well-ordered subsets of the real line and described the extension to arbitrary colour sets. They also obtained this bound on every nonempty subset of the real line under full visibility, when each prisoner sees every hat except his own. They conjectured that one-way visibility suffices \cite[Conjecture~1.7]{HegedusKovacs2026}.

We prove the conjecture for every linear order and determine where the incorrect guess can occur. Recall that $A\subseteq S$ is \emph{coinitial} in $S$ if for every $t\in S$ there exists an $a\in A$ with $a\leq t$. We work in ZFC and write $\N=\{0,1,2,\ldots\}$.

\begin{Th} \label{thm:main}
Let $S$ be a nonempty linearly ordered set and let $C$ be a set of at least two colours. In the one-way visibility game the prisoners can guarantee at most one incorrect guess, and this bound is best possible.

A set $A\subseteq S$ is coinitial in $S$ if and only if there is a strategy guaranteeing at most one incorrect guess under which all prisoners outside $A$ always guess correctly. Moreover,
\begin{enumerate}
    \item If $S$ has a first element, then under every strategy guaranteeing at most one incorrect guess, every prisoner after the first guesses correctly.
    \item If $S$ has no first element and $A$ is coinitial in $S$, the prisoners can choose such a strategy so that exactly one guess is incorrect on every hat assignment and it occurs in $A$.
\end{enumerate}
\end{Th}

To illustrate the case without a first prisoner, consider $S=(0,1)$. Partition $S$ into the intervals
$$
B_n=\left[\frac1{n+1},\frac1n\right)\qquad(n=1,2,\ldots).
$$
These intervals, read from left to right, have order type $\omega^*$, the reverse of the natural numbers. Regard each interval as a single prisoner whose hat colour is a suitable sum of the colours in that interval. Everyone in $B_n$ hears the guesses in the intervals to its left and sees the hats in those to its right. Thus the prisoners in $B_n$ can all use the same strategy on $\omega^*$ to determine the prescribed sum of their guesses. They can realise this sum with only the prisoner at the left endpoint possibly guessing incorrectly. In this way a strategy with exactly one error on $\omega^*$ gives one on $(0,1)$, with the error at a point $1/(n+1)$ for some $n\geq1$.

What property of the sum can take the place of induction? Suppose that, within an interval, each prisoner completes his mixed sequence with his own guess so that the resulting sequence has a prescribed sum. For fixed hats, two such completions at $t$ agree beyond $t$. If the sum is additive, the difference of two compatible guess sequences must therefore have sum zero on every initial segment with a greatest element. To deduce uniqueness we need a sum for which this forces the difference to vanish. We call such a sum \emph{separating}.

Every nonempty subset of the real line without a first element has a countable coinitial subset, so the reduction to $\omega^*$ applies. For arbitrary linear orders we may need uncountably many blocks. The same notion of sum that allows us to treat a block as a single prisoner will also allow us to communicate the sum of infinitely many discrepancies by a single hint.

In \cref{sec:parity} we relate separation to the parity strategy. In \cref{sec:strategies} we prove \cref{thm:main}, determine the exact sets of possible error positions and show that, without a first prisoner, linear rules can guarantee finitely many errors on each assignment but no uniform finite bound. We defer the construction of the separating functional to \cref{sec:algebra} so that the strategies can be read independently of its proof.

\section{Compatible guess sequences and parity} \label{sec:parity}

We recall two observations about compatible guess sequences. The first gives the lower bound in \cref{thm:main} and appeared in \cite{HegedusKovacs2026}.

\begin{Prop} \label{prop:zero-errors}
Let $S$ be a nonempty standing set and let $C$ contain at least two colours. No strategy can guarantee that every prisoner guesses correctly.
\end{Prop}

\begin{proof}
Fix $t\in S$ and consider two hat sequences that differ only at $t$. If every guess were correct in both cases, then the prisoner at $t$ would hear the same guesses and see the same hats in both. The strategy would prescribe the same guess at $t$, although the two hat colours there are different.
\end{proof}

We shall also use the following observation when proving uniqueness on standing sets without a first element.

\begin{Lemma} \label{lem:first-difference}
Suppose that $\mathbf{g}$ and $\mathbf{h}$ are two distinct guess sequences compatible with the same hat sequence under the same strategy. Then the set of positions at which they differ has no first element. In particular, for fixed hats and strategy, two compatible guess sequences differing at only finitely many positions must be identical.
\end{Lemma}

\begin{proof}
At a first disagreement, the prisoner would hear the same earlier guesses in both sequences. Since the visible hats are also the same, the strategy would prescribe the same guess.
\end{proof}

\subsection{Parity on a standing set with a first element}

Whenever $S$ has a first element $a$, put $S^*=S\setminus\{a\}$, otherwise let $S^*=S$. Write $\mathbf{x}^*$ for the restriction of a sequence $\mathbf{x}$ to $S^*$.

Assume throughout this subsection that $a=\min (S)$. First take $C=\{0,1\}=\F_2$. A \emph{parity function} is a map $P:\F_2^{S^*}\to\F_2$ which changes value whenever a single coordinate is changed. To obtain such a function, choose one representative of each equivalence class modulo finite differences. If $r(\mathbf{x}^*)$ is the representative of the class of $\mathbf{x}^*$, take $P(\mathbf{x}^*)$ to be the parity of the number of positions at which $\mathbf{x}^*$ and $r(\mathbf{x}^*)$ differ. For the countable binary game, see also Geschke, Lubarsky and Rahn \cite{GeschkeLubarskyRahn2015}. Kada and Shizuma use group-valued parity functions to relate three versions of the countable game \cite{KadaShizuma2020}. The representative construction for arbitrary infinite index sets and abelian groups of colours appears in \cite{Shizuma2025}.

Conversely, let $P$ be a parity function and suppose $S^*\neq\varnothing$. Each class contains a sequence of parity zero, since changing a single coordinate preserves the class and changes the parity. Choose such a sequence as the representative of its class. Changing the finitely many coordinates at which a sequence differs from its representative then recovers $P$ by the construction above. When $S=\{a\}$, a parity function may take either value on the empty sequence.

For two sequences on the same linearly ordered set, write $\langle\mathbf{x},\mathbf{y}\rangle^t$ for the sequence equal to $\mathbf{x}$ up to and including $t$ and to $\mathbf{y}$ after $t$. In particular, completing the mixed sequence $\mathbf{m}^t$ at $t$ with the guess $g_t$ gives the sequence $\mathbf{M}^t=\langle\mathbf{g},\mathbf{c}\rangle^t$.

More generally, let $C$ be finite and let $P:C^{S^*}\to C$ be bijective in each coordinate when the others are fixed. In the strategy \emph{associated with $P$}, the first prisoner guesses $g_a=P(\mathbf{c}^*)$. Each prisoner at $t>a$ chooses the unique guess for which $P((\mathbf{M}^t)^*)=g_a$. For two colours, $P$ is a parity function and we call the associated strategy a \emph{parity strategy}.

We call $P$ \emph{separating} if, for all $\mathbf{c}^*,\mathbf{g}^*\in C^{S^*}$,
\begin{equation}\label{eq:parity}
    \mathbf{g}^*\neq\mathbf{c}^*
    \quad\Longrightarrow\quad
    P\bigl(\langle\mathbf{g}^*,\mathbf{c}^*\rangle^t\bigr)\neq P(\mathbf{c}^*)
    \quad\text{for some }t\in S^*.
\end{equation}

For $S=[0,1]$ and two colours, the separation criterion below was formulated in \cite[Remark~3.10]{HegedusKovacs2026}.

\begin{Prop} \label{prop:parity}
Let $S$ be a linearly ordered set with a first element and let $C$ be a finite set of at least two colours. A strategy guarantees at most one incorrect guess if and only if it is the strategy associated with a separating map $P:C^{S^*}\to C$ that is bijective in each coordinate.
\end{Prop}

\begin{proof}
For a map $P$ bijective in each coordinate, the guess sequence with $g_a=P(\mathbf{c}^*)$ and $\mathbf{g}^*=\mathbf{c}^*$ is always compatible. Indeed, at every $t>a$ its completed sequence on $S^*$ is $\mathbf{c}^*$. Any other sequence with the same first guess is compatible precisely when, for every $t>a$, its completion on $S^*$ has the announced value under $P$. Thus the strategy has a unique compatible guess sequence for all hats if and only if $P$ satisfies \cref{eq:parity}. It remains to show that every strategy guaranteeing at most one incorrect guess has this form.

Fix such a strategy and let $P=F_a$. For given hats on $S^*$, choose $c_a$ different from the first guess $P(\mathbf{c}^*)$. Every prisoner after $a$ must then guess correctly. No prisoner sees $c_a$, so changing it does not affect whether $\mathbf{g}$ is compatible with $\mathbf{c}$. Thus every later guess is correct for every choice of $c_a$, and the play has no errors exactly when $c_a=P(\mathbf{c}^*)$.

Changing only $c_t$ for some $t>a$ must change the first guess, since otherwise the prisoner at $t$ would receive the same information and have to guess two different colours. Thus $P$ is injective in each coordinate and, by finiteness of $C$, bijective in each coordinate.

It remains to determine the later rules on \emph{every} input. Fix $t>a$ and a mixed sequence with first announcement $b$. On $S^*$, complete this input at $t$ to the unique $\mathbf{x}^*$ with $P(\mathbf{x}^*)=b$. With these hats on $S^*$ the first prisoner announces $b$ and every later prisoner guesses correctly. This realises the given input at $t$ and forces the rule to return $x_t$. The first paragraph now gives separation.
\end{proof}

\begin{Rem}
For infinite $C$, strategies guaranteeing at most one incorrect guess need not take this form. For example, if $C=\N$ and there are two prisoners, the first may announce twice the value of the second hat. The second prisoner guesses correctly by halving the announcement, which is always even. The second prisoner's rule may be defined arbitrarily on odd announcements, which never occur.
\end{Rem}

The example from the introduction can now be seen directly from \cref{eq:parity}. On $S^*=(0,1]$ with $C=\{0,1\}$, choose the sequences $\ind_{(u,1]}$, $0\le u\le1$, as representatives of their respective classes. This is possible because any two of these sequences differ at infinitely many positions. For $\mathbf{c}^*\equiv1$ and $\mathbf{g}^*\equiv0$, both $\mathbf{c}^*=\ind_{(0,1]}$ and $\langle\mathbf{g}^*,\mathbf{c}^*\rangle^t=\ind_{(t,1]}$ have parity zero for every $t\in S^*$. Thus with $g_0=0$ both $\mathbf{g}^*\equiv 1$ and $\mathbf{g}^*\equiv 0$ are compatible.

For countably infinite $S$ with first element $a$ and $C=\{0,1\}$, every strategy guaranteeing at most one incorrect guess has the property that $F_a^{-1}(1)$ is nonmeasurable for the fair product measure and lacks the Baire property. Indeed, identify $S^*$ with $\N$ by any bijection and apply the result of Geschke, Lubarsky and Rahn \cite{GeschkeLubarskyRahn2015} to the parity function $F_a$ given by \cref{prop:parity}.

\subsection{Separation by initial segments}

Let $B$ be a linearly ordered set and let $\mathbf{d}$ be a sequence on $B$ with values in an abelian group, written additively. For $t\in B$, let $\mathbf{d}_{\le t}$ be the truncation of $\mathbf{d}$ at $t$, defined on all of $B$ by
$$
(\mathbf{d}_{\le t})_s=
\begin{cases}
d_s, & s\le t,\\
0,   & s>t.
\end{cases}
$$
The \emph{support} of $\mathbf{d}$ is $\supp(\mathbf{d})=\{s\in B:d_s\neq 0\}$. A map on sequences \emph{extends finite summation} if its value on every sequence $\mathbf{d}$ of finite support is $\sum_{s\in\supp(\mathbf{d})}d_s$.

\begin{Th}[Existence of a separating functional] \label{thm:functional}
Let $B$ be a linearly ordered set and let $K$ be a field. There exists a $K$-linear functional $L:K^B\to K$ extending finite summation such that, for every $\mathbf{v}\in K^B$,
\begin{equation}\label{eq:detect}
    L(\mathbf{v}_{\le t})=0\text{ for every }t\in B
    \qquad\Longrightarrow\qquad \mathbf{v}=\mathbf{0}.
\end{equation}
\end{Th}

We call a linear functional satisfying \cref{eq:detect} \emph{separating}. We write $K^{(I)}$ for the space of finitely supported functions from a set $I$ to $K$.

We postpone the proof of \cref{thm:functional} to \cref{sec:algebra}. When $S$ has a first element, taking $K=\F_2$ and $B=S^*$ gives the separating parity function required in \cref{prop:parity}. Indeed, changing one coordinate changes $L$ by $1$, since $L$ extends finite summation. Moreover,
$$
L\bigl(\langle\mathbf{g}^*,\mathbf{c}^*\rangle^t\bigr)-L(\mathbf{c}^*)
=L\bigl((\mathbf{g}^*-\mathbf{c}^*)_{\leq t}\bigr).
$$
If $\mathbf{g}^*\neq\mathbf{c}^*$, the right-hand side is nonzero for some $t\in S^*$ by \cref{eq:detect}.

When is every linear extension of finite summation separating? On a well-order, truncating a nonzero sequence at the least point of its support isolates a single nonzero term. Sometimes the difference of two truncations does the same, as in the argument for backwards well-ordered sets in \cite{HegedusKovacs2026}. Together these two observations give an exact criterion.

\begin{Prop} \label{prop:all-extensions}
Let $K$ be a field and let $B$ be a linearly ordered set. Every linear functional $L:K^B\to K$ extending finite summation satisfies \cref{eq:detect} if and only if every nonempty set $D\subseteq B$ has a least element or admits points $s<t$ in $B$ such that
$$
D\cap(s,t]=\{t\}.
$$
\end{Prop}

\begin{proof}
First, assume that every nonempty subset of $B$ satisfies at least one of the two alternatives in the statement. Let $L$ be a linear extension of finite summation, take $0\neq\mathbf{d}\in K^B$, and put $D=\supp(\mathbf{d})$. If $D$ has a least element $t$, then $L(\mathbf{d}_{\leq t})=d_t\neq 0$. Otherwise choose $s<t$ in $B$ with $D\cap(s,t]=\{t\}$. The truncations at $s$ and $t$ differ only at $t$, so
$$
L(\mathbf{d}_{\leq t})-L(\mathbf{d}_{\leq s})=d_t\neq 0.
$$
Thus some truncation of $\mathbf{d}$ has nonzero value under $L$.

Conversely, suppose that a nonempty $D\subseteq B$ fails the condition. Since $D$ has no least element, every nonempty initial segment of $D$ is infinite. Also, for $s<t$ in $B$, every nonempty set $D\cap(s,t]$ is infinite. Indeed, if such a set were finite with least element $u$, then $D\cap(s,u]=\{u\}$.

Let $V$ be the span of the truncations of $\ind_D$. A linear combination of truncations at $t_1<\cdots<t_n$ is constant on each of the sets $D\cap(-\infty,t_1]$ and $D\cap(t_i,t_{i+1}]$, and vanishes elsewhere. Each nonempty one of these sets is infinite, so every nonzero member of $V$ has infinite support. Hence $V\cap K^{(B)}=\{0\}$. We may therefore extend finite summation to $K^{(B)}\oplus V$ by assigning value zero on $V$, and then extend it linearly to $K^B$. The resulting functional vanishes on every truncation of $\ind_D$, although $\ind_D\neq 0$.
\end{proof}

In particular, $D=B=(0,1]$ fails the criterion. The proof gives a linear extension of finite summation that vanishes on every truncation of the constant sequence $\ind$.

\begin{Rem}
Recall that a linear order is \emph{scattered} if it contains no copy of $(\mathbb{Q},<)$ \cite{Rosenstein1982}. The condition of \cref{prop:all-extensions} holds on every scattered order. Indeed, in a scattered order, every nonempty subset without a least element contains two points consecutive in that subset. Otherwise a countable dense suborder without endpoints could be constructed recursively between any two of its points. The condition also holds on some non-scattered orders. For example, in the lexicographic order on $\mathbb{Q}\times\mathbb{Z}$, which embeds into $\R$ by countability, every point has an immediate predecessor, while $\mathbb{Q}\times\{0\}$ is a copy of $\mathbb{Q}$.
\end{Rem}

\section{Strategies on linearly ordered standing sets} \label{sec:strategies}

\subsection{Blocks with a first prisoner} \label{sec:blocks}

We first extend the parity strategy to arbitrary colour sets. Let $G$ be an abelian group, written additively. For a linearly ordered set $B$, a \emph{separating sum} is a homomorphism $Q:G^B\to G$ which extends finite summation and satisfies \cref{eq:detect} with $Q$ in place of $L$. If $\mathbf{x},\mathbf{y}\in G^B$ agree at every coordinate other than $t$, then $\mathbf{y}-\mathbf{x}$ is supported on $\{t\}$, so

\begin{equation}\label{eq:groupsum}
    Q(\mathbf{y})-Q(\mathbf{x})=Q(\mathbf{y}-\mathbf{x})=y_t-x_t.
\end{equation}

Given a colour set $C$ with $|C|\ge2$, we can choose a group structure on $C$ which admits a separating sum on every linearly ordered set $B$. If $|C|=p_1\cdots p_k$ is finite, with each $p_i$ prime, identify $C$ with the additive group of $\prod_{i=1}^k\F_{p_i}$ and apply \cref{thm:functional} in each coordinate. If $|C|=\kappa$ is infinite, take the additive group of the field of rational functions in $\kappa$ variables over $\F_2$. This field has cardinality $\kappa$, so \cref{thm:functional} applies directly. The choice of group matters as by Specker's theorem \cite{Specker1950}, every homomorphism $\mathbb Z^\N\to\mathbb Z$ vanishes on all but finitely many coordinate vectors, so none extends finite summation.

In the classical finite binary strategy, the first prisoner announces the parity of the number of red hats ahead, which guarantees that the sum of all guesses in $\F_2$ is zero. We will need a slightly more general version of this idea. Namely, we would like to prescribe the sum of all guesses in advance, allowing it to be an arbitrary colour $b$. The reason for this additional freedom will become apparent when we partition the standing set into blocks and regard each block as a single prisoner. The prescribed sum will then play the role of the guess of that prisoner.

The following lemma shows that whenever a block has a first prisoner, any prescribed sum can be achieved with everyone except possibly the first prisoner guessing correctly.

\begin{Lemma}[A prescribed sum on a block] \label{lem:block}
Let $B$ be a linearly ordered set with first element $a$, and let $Q:G^B\to G$ be a separating sum. Suppose $b\in G$ is known to all prisoners in $B$. At each $t$, let the prisoner choose the guess $g_t$ for which $Q(\mathbf{M}^t)=b$. This rule gives a unique guess on every input. For every hat sequence $\mathbf{c}\in G^B$, the unique compatible guess sequence is
\begin{equation}\label{eq:block}
    g_a=c_a+b-Q(\mathbf{c}),\qquad g_t=c_t\quad(t\in B\setminus\{a\}).
\end{equation}
Thus $Q(\mathbf{g})=b$, and the first prisoner guesses incorrectly precisely when $b\neq Q(\mathbf{c})$.
\end{Lemma}

\begin{proof}
Let $\mathbf{z}^t$ be the mixed sequence at $t$ completed by zero. By \cref{eq:groupsum} the required guess at $t$ is $b-Q(\mathbf{z}^t)$. Now take $\mathbf{g}$ as in \cref{eq:block}. For every $t$, the completed sequence $\mathbf{M}^t$ contains $g_a$ at $a$ and the true hat colours everywhere else. Its sum is therefore $Q(\mathbf{c})+g_a-c_a=b$, proving compatibility.

If $\mathbf{g}'$ is another compatible sequence, both completions at $t$ have sum $b$. Consequently
$$
Q\bigl((\mathbf{g}-\mathbf{g}')_{\le t}\bigr)
=Q\bigl(\langle\mathbf{g},\mathbf{c}\rangle^t\bigr)
-Q\bigl(\langle\mathbf{g}',\mathbf{c}\rangle^t\bigr)=0
\qquad(t\in B).
$$
Separation of $Q$ gives $\mathbf{g}=\mathbf{g}'$.
\end{proof}

Taking $B=S$ and $b=0$ gives the upper bound in \cref{thm:main} when $S$ has a first element. Moreover, when $G$ is the additive group of a field $K$, taking the $K$-linear functional of \cref{thm:functional} for $Q$ makes the rule $g_t=-Q(\mathbf{z}^t)$ linear.

The prescribed sum can also depend on what the prisoners hear and see outside $B$. Recall that $B\subseteq S$ is \emph{convex in $S$} if every point of $S$ between two members of $B$ belongs to $B$. Given a partition into convex blocks, we will regard each block as a single prisoner whose hat colour is the sum of the hats in the block and whose guess is the sum of its guesses.

\begin{Prop}[Composition of blocks] \label{prop:blocks}
Let $A$ be a partition of a nonempty linearly ordered set $S$ into nonempty convex blocks. Suppose that each $B\in A$ has a first element $a_B$ and a separating sum $Q_B:G^B\to G$ on the same abelian colour group $G$. Order the blocks by $B\prec D$ if $a_B<a_D$, identifying $A$ with the standing set $\{a_B:B\in A\}$.

Every strategy on $A$ induces a strategy on $S$ with the following property. For a fixed hat sequence $\mathbf{c}$ on $S$, give block $B$ the hat colour $\alpha_B=Q_B(\mathbf{c}|_B)$. Then
$$
\mathbf{g}\longmapsto (b_B)_{B\in A},
\qquad b_B=Q_B(\mathbf{g}|_B),
$$
is a bijection between the guess sequences compatible with $\mathbf{c}$ on $S$ and those compatible with $(\alpha_B)_{B\in A}$ on $A$. In corresponding plays, the positions of the incorrect guesses on $S$ are precisely
$$
\{a_B:B\in A,\ b_B\neq\alpha_B\}.
$$
\end{Prop}

\begin{proof}
Let $(F_B)_{B\in A}$ be the given strategy on $A$. Each prisoner in $B$ hears all guesses in every block $D\prec B$ and sees all hats in every block $D\succ B$. Hence all prisoners in $B$ can determine the same mixed sequence $\mathbf{y}^B$ on $A\setminus\{B\}$, given by
$$
y^B_D=
\begin{cases}
    Q_D(\mathbf{g}|_D),&D\prec B,\\
    Q_D(\mathbf{c}|_D),&B\prec D.
\end{cases}
$$
They now use $F_B(\mathbf{y}^B)$ as the prescribed sum in \cref{lem:block}. More explicitly, if $\mathbf{z}^t_B$ denotes the restriction of the mixed sequence of prisoner $t\in B$ to $B\setminus\{t\}$, completed by zero at $t$, then his guess is
$$
g_t=F_B(\mathbf{y}^B)-Q_B(\mathbf{z}^t_B).
$$

By \cref{lem:block}, in every compatible play on $S$ we have $Q_B(\mathbf{g}|_B)=F_B(\mathbf{y}^B)$ for every $B\in A$. Thus the block sums form a compatible guess sequence on $A$.

Conversely, given a compatible play $(b_B)_{B\in A}$ on $A$, put
$$
g_{a_B}=c_{a_B}+b_B-\alpha_B,\qquad
g_t=c_t\quad(t\in B\setminus\{a_B\}).
$$
By \cref{lem:block} these are the unique guesses within $B$ for the prescribed sum $b_B$. Since the guesses in every earlier block have the prescribed sum, the rule at $B$ indeed gives $b_B$. This constructs the inverse map. The formula also shows that each incorrect guess on $A$ corresponds to exactly one incorrect guess on $S$, at the first position of the corresponding block.
\end{proof}

\subsection{The reverse sequence and the real line}

One might wonder whether the existence of a first prisoner is actually necessary in \cref{lem:block}. It turns out that, without a first prisoner, the same strategy exhibits precisely the unexpected behaviour described in \cref{thm:perfect-or-none}.

\begin{proof}[Proof of \cref{thm:perfect-or-none}]
First suppose that $S$ has a first element $a$. Since no prisoner sees the hat at $a$, changing its colour cannot affect whether a given guess sequence is compatible with the hat sequence. Consequently, fixing all hats except the first one, either every colour of the first hat admits a compatible guess sequence or none of them does. Thus no strategy can have the desired property.

Suppose now that $S$ has no first element. Equip $C$ with the abelian group structure chosen in \cref{sec:blocks} and let $Q:G^S\to G$ be a separating sum. Fix any $b\in G$ and use the same strategy as in \cref{lem:block}, requiring every prisoner $t\in S$ to choose the unique guess satisfying $Q(\mathbf{M}^t)=b$.

We claim that a hat sequence $\mathbf{c}$ admits a compatible guess sequence if and only if $Q(\mathbf{c})=b$, in which case its unique compatible guess sequence is $\mathbf{g}=\mathbf{c}$. Indeed, suppose that $\mathbf{g}$ is compatible with $\mathbf{c}$ and put $\mathbf{d}=\mathbf{g}-\mathbf{c}$. Then
$$
Q(\mathbf{d}_{\le t})=b-Q(\mathbf{c}) \qquad(t\in S).
$$
Fix any $s\in S$. Since the right-hand side is independent of $t$, every truncation of $\mathbf{d}-\mathbf{d}_{\le s}$ has sum zero. By separation, $\mathbf{d}=\mathbf{d}_{\le s}$. As $s$ was arbitrary and $S$ has no first element, this implies that $\mathbf{d}=\mathbf{0}$. Consequently, $\mathbf{g}=\mathbf{c}$ and $Q(\mathbf{c})=b$. Conversely, if $Q(\mathbf{c})=b$, then $\mathbf{g}=\mathbf{c}$ is clearly compatible with $\mathbf{c}$, proving the claim.

Finally, fix any $t\in S$ and assign hats arbitrarily to all prisoners except $t$. By \cref{eq:groupsum}, there is exactly one choice of $c_t$ for which $Q(\mathbf{c})=b$. By the preceding claim, this is precisely the unique choice admitting a compatible guess sequence, and in this case every prisoner guesses correctly.
\end{proof}

Thus the prescribed-sum rule forces every compatible play to be perfect, at the cost of existence for some hat assignments. To guarantee a play for every assignment, we need a way to designate a prisoner to give a hint.

We begin with $S=\{1/n:n\in\mathbb Z_{>0}\}$, of order type $\omega^*$. As we shall see, every nonempty subset of $\R$ without a first element can be partitioned into convex blocks with first elements, ordered like $\omega^*$.

In the binary strategy on $\omega^*$ of \cite[Theorem~3.3]{HegedusKovacs2026}, the position of the hinting prisoner encodes the entire finite set of discrepancies between the hat sequence and its representative. Here we make use of the observation that only finitely many prisoners remain after the hinting prisoner. Consequently, it suffices to communicate the sum of these discrepancies, after which the remaining prisoners can essentially follow the strategy of the finite game.

The hint must be recognisable even when the sum is zero. We distinguish zero from nonzero sums by the position of the hint, as in the full-visibility argument of \cite[Theorem~4.5]{HegedusKovacs2026}. We retain the alarm mechanism from the binary strategy to ensure that the representative recovered from the guesses is the representative of the hats.

\begin{Th} \label{thm:reverse}
For every nontrivial abelian colour group $G$, there is a strategy on $\omega^*$ under which every hat sequence admits a unique compatible guess sequence and exactly one prisoner guesses incorrectly.
\end{Th}

\begin{proof}
In this proof and the next two remarks, we write sequences in the guessing order, so that $\mathbf{x}=(\ldots,x_3,x_2,x_1)$, where $x_n$ corresponds to the prisoner standing at $1/n$. Thus the prisoner at $1/n$ hears the guesses at indices $i>n$ and sees the hats at indices $i<n$. For example, the prisoner at $1/3$ observes the mixed sequence
$$
\mathbf{m}^{1/3}=(\ldots,g_6,g_5,g_4,\_,c_2,c_1).
$$

\medskip
\setcounter{proofstep}{0}
\proofstep{step:reverse:hint}{Choosing the representative and determining the hint.}

Fix $\varepsilon\in G\setminus\{0\}$ and choose a representative $r(\mathbf{x})$ for each equivalence class of sequences $\mathbf{x}\in G^{\mathbb Z_{>0}}$ modulo finite differences. Each prisoner obtains a representative by completing his mixed sequence arbitrarily. Observe that for any proposed guess sequence $\mathbf{g}$, all prisoners obtain the same representative $\mathbf{r}=r(\mathbf{g})$, since any completion of the mixed sequence of the prisoner at $1/n$ agrees with $\mathbf{g}$ at all indices $i>n$. We call $c_i\neq r_i$ a \emph{discrepancy} and $g_i\neq r_i$ a \emph{deviation}.

To determine the hint from a finite set $D\subseteq\mathbb Z_{>0}$ of discrepancies with differences $v_i\neq0$, put
$$
q=\sum_{i\in D}v_i
\qquad\text{and}\qquad
k=\max(D\cup\{0\}).
$$
Of the two consecutive indices $k+1$ and $k+2$, choose the odd one if $q=0$ and the even one otherwise. Denote the chosen index by $h$, and put $u=\varepsilon$ if $q=0$, while $u=q$ otherwise. In particular, if $D=\varnothing$, then $(h,u)=(1,\varepsilon)$.

The prisoner at $1/h$ gives the \emph{hint} by guessing $r_h+u$. Observe that this prisoner precedes all prisoners whose indices belong to $D$, and his guess always differs from the representative. Furthermore, the parity of $h$ indicates whether the sum to be communicated is zero.

\medskip
\proofstep{step:reverse:strategy}{Construction of the strategy.}

The strategy for the prisoner at $1/n$ depends on whether he has already heard a deviation from the representative.

\begin{itemize}
    \item \emph{A deviation is heard.} Take the earliest prisoner whose guess differs from the representative, standing at $1/h$. In other words, let $h$ be the largest index $i>n$ for which $g_i\neq r_i$. Such a largest index exists since $\mathbf{g}$ and $\mathbf{r}$ differ at only finitely many positions. Take $q=0$ if $h$ is odd and $q=g_h-r_h$ if $h$ is even. Guess the unique colour $g_n$ satisfying
    \begin{equation}\label{eq:checksum}
        \sum_{i<n}(c_i-r_i)+(g_n-r_n)+\sum_{n<i<h}(g_i-r_i)=q.
    \end{equation}

    \item \emph{No deviation is heard.} Let $D=\{i<n:c_i\neq r_i\}$ and calculate $(h,u)$ from the visible differences $v_i=c_i-r_i$ for $i\in D$, as described in \cref{step:reverse:hint}. If $n=h$, give the hint by guessing $r_n+u$. If $n\neq h$ and $n\ge2$ with $c_{n-1}\neq r_{n-1}$, give an \emph{alarm} by guessing $r_n+\varepsilon$. In all other cases guess $r_n$.
\end{itemize}

The purpose of the alarm is to ensure that in every compatible play the representative determined by the heard guesses agrees with the representative of the true hat sequence. We shall see in \cref{step:reverse:uniqueness} why this is necessary.

\medskip
\proofstep{step:reverse:existence}{Existence of a compatible guess sequence.}

Fix a hat sequence $\mathbf{c}$ and put $\mathbf{r}=r(\mathbf{c})$. Let $D=\{i:c_i\neq r_i\}$ and calculate $(h,u)$ from all the differences $v_i=c_i-r_i$ for $i\in D$. We claim that the guess sequence given by
$$
g_h=c_h+u,\qquad g_i=c_i\quad(i\neq h)
$$
is compatible.

Since $\mathbf{g}$ and $\mathbf{c}$ differ at only one position, every prisoner obtains the correct representative $\mathbf{r}$. Furthermore, by the choice of $h$, we have $c_i=r_i$ for every $i\geq h$.

\begin{itemize}
    \item \emph{Before the hint ($n>h$).} The prisoner at $1/n$ hears no deviation from the representative and sees all the discrepancies between $\mathbf{c}$ and $\mathbf{r}$. Thus he calculates the hinting position $1/h$. Since $n\neq h$ and $c_{n-1}=r_{n-1}$, he gives neither a hint nor an alarm, correctly guessing $r_n=c_n$.

    \item \emph{At the hint ($n=h$).} The prisoner at $1/h$ also hears no deviation from the representative and sees all the discrepancies. He therefore gives the hint by guessing $r_h+u=c_h+u$.

    \item \emph{After the hint ($n<h$).} The prisoner at $1/n$ identifies the prisoner at $1/h$ as the earliest prisoner whose guess differs from the representative. Hence he correctly determines the sum $q=\sum_{i<h}(c_i-r_i)$. Since $g_i=c_i$ for every $n<i<h$, the unique guess satisfying \cref{eq:checksum} is indeed $g_n=c_n$.
\end{itemize}

Thus the proposed guess sequence is compatible with $\mathbf{c}$ and only the prisoner at $1/h$ guesses incorrectly.

\medskip
\proofstep{step:reverse:uniqueness}{Uniqueness of the compatible guess sequence.}

By \cref{lem:first-difference}, it suffices to show that every compatible guess sequence differs from $\mathbf{c}$ at only finitely many positions. This is where the alarm rule plays a crucial role.

Let $\mathbf{g}'$ be any compatible guess sequence and put $\mathbf{r}'=r(\mathbf{g}')$. Since $\mathbf{g}'$ and $\mathbf{r}'$ differ at only finitely many positions, we can choose $N$ such that $g'_i=r'_i$ for every $i\ge N$.

We claim that $c_i=r'_i$ for every $i\ge N$. Suppose otherwise, and fix some $i\ge N$ with $c_i\neq r'_i$. Consider the prisoner at $1/(i+1)$, immediately preceding the prisoner at $1/i$. He hears no deviation from $\mathbf{r}'$, but sees that the hat of the prisoner immediately following him differs from $\mathbf{r}'$. Consequently, he must give either a hint or an alarm, in both cases implying $g'_{i+1}\neq r'_{i+1}$, a contradiction.

Hence
$$
g'_i=r'_i=c_i\qquad(i\ge N).
$$
In particular, $\mathbf{g}'$ differs from $\mathbf{c}$ at only finitely many positions, and therefore also differs from the proposed guess sequence $\mathbf{g}$ at only finitely many positions. By \cref{lem:first-difference}, we conclude that $\mathbf{g}'=\mathbf{g}$, completing the proof.
\end{proof}

\begin{Rem}
Observe that in the unique compatible guess sequence constructed above, no prisoner ever gives an alarm. Nevertheless, omitting the alarm rule can destroy uniqueness.

Indeed, let $G=\F_2$, fix any representative $\mathbf{r}$, and consider the hat sequence and proposed guess sequence given by
$$
\mathbf{c}-\mathbf{r}=(\ldots,1,1,1,0), \qquad \mathbf{g}-\mathbf{r}=(\ldots,0,0,0,1).
$$
Since $\mathbf{g}$ differs from $\mathbf{r}$ at only one position, every prisoner obtains the representative $\mathbf{r}$. Furthermore, the only guess differing from $\mathbf{r}$ is that of the last prisoner, standing at $1$, so no prisoner hears any deviation from the representative.

The prisoners at $1$ and $1/2$ both see no discrepancies and therefore calculate $h=1$. For every $n\ge3$, the prisoner at $1/n$ observes precisely $n-2$ discrepancies, at indices $2,\ldots,n-1$. Hence the two candidates for the hinting index are $n$ and $n+1$. If $n$ is even, the sum of the visible discrepancies is zero, so the odd index is chosen. If $n$ is odd, the sum is nonzero, so the even index is chosen. In both cases we obtain $h=n+1$.

Thus, without the alarm rule, the prisoner at $1$ gives the hint and every other prisoner guesses his colour from the representative. Hence $\mathbf{g}$ is compatible with $\mathbf{c}$, although every prisoner guesses incorrectly. On the other hand, the guess sequence constructed in the proof remains compatible, since it never uses the alarm rule.
\end{Rem}

\begin{Rem}\label{rem:perfect-reverse}
The strategy in \cref{thm:reverse} guarantees that exactly one prisoner guesses incorrectly for every hat assignment. One might wonder whether it is possible to guarantee at most one incorrect guess while allowing some hat assignments for which everyone guesses correctly. In fact, we can prescribe exactly one such hat assignment in every equivalence class modulo finite differences.

To see this, choose the desired hat assignments as the representatives of their respective equivalence classes. Modify only the strategy of the last prisoner, standing at $1$. If he hears no guess differing from the representative, let him guess $r_1$ instead of giving the hint. In every other case, let him follow the original strategy.

Observe that changing the strategy of the last prisoner preserves the existence and uniqueness of the compatible guess sequence, since no other prisoner hears his guess.

If $\mathbf{c}=r(\mathbf{c})$, then the discrepancy set is empty, so the original strategy designates the prisoner at $1$ as the hinting prisoner. Under the modified strategy, he therefore guesses correctly, just as everyone else does. If $\mathbf{c}\neq r(\mathbf{c})$, then the discrepancy set is nonempty, implying $h\geq 2$. Hence the last prisoner hears the hint and follows the original strategy, so exactly one prisoner guesses incorrectly.

Consequently, the hat assignments for which every prisoner guesses correctly are precisely the chosen representatives.
\end{Rem}

We can now settle \cite[Conjecture~1.7]{HegedusKovacs2026}.

\begin{proof}[Proof of the upper bound in \cref{thm:main} for $S\subseteq\R$]
Let $A$ be a coinitial subset of $S$. If $S$ has a first element $a$, then $a\in A$ and \cref{lem:block} with prescribed sum zero gives the required strategy.

Suppose now that $S$ has no first element. Choose a strictly decreasing coinitial sequence $(a_n)_{n\in\N}$ in $A$. Such a sequence exists since $\inf (A)=\inf (S)$ in the extended real line and $A$ has no first element. Put
$$
B_0=\{t\in S:a_0\leq t\},\qquad
B_n=\{t\in S:a_n\leq t<a_{n-1}\}\quad(n\geq1).
$$
The blocks $B_n$ partition $S$ in the order $\ldots,B_2,B_1,B_0$, and each $B_n$ has first element $a_n$.

Apply \cref{thm:reverse} to the blocks and use \cref{prop:blocks} with the separating sums supplied by \cref{thm:functional}. For every hat assignment there is a unique compatible guess sequence, and the only incorrect guess occurs at one of the points $a_n\in A$.
\end{proof}

\subsection{Standing sets of arbitrary coinitiality} \label{sec:arbitrary-orders}

The reverse of the first uncountable ordinal has no countable coinitial subset. To treat such orders, we shall replace agreement off a finite set by agreement on a tail of an ordinal. Two difficulties arise. A sequence may differ from its representative at infinitely many positions, and a prisoner may hear deviations without hearing a first one. We deal with the former by a separating sum and the latter by an additional rule that will never be used in a compatible play.

\begin{proof}[Proof of \cref{thm:main}]
The lower bound follows from \cref{prop:zero-errors}. We first establish the necessity of coinitiality. Indeed, if $A$ is not coinitial, choose $t\in S$ such that no member of $A$ lies at or before $t$. Consider two hat sequences differing only at $t$. If all prisoners outside $A$ were to guess correctly, the prisoner at $t$ would hear the same guesses and see the same hats in both plays, although his two hat colours are different.

Suppose now that $A$ is coinitial. Equip $C$ with the abelian group structure chosen in \cref{sec:blocks}. If $S$ has a first element $a$, then $a\in A$ and \cref{lem:block} with prescribed sum zero gives the required strategy. Under any strategy guaranteeing at most one incorrect guess, changing only the hat at $a$ leaves the entire compatible guess sequence unchanged, since nobody sees this hat. For fixed hats after $a$, choose $c_a$ different from the first guess. All later guesses must then be correct, and they remain correct for every choice of $c_a$.

It remains to consider the case when $S$ has no first element. If $S$ has a countable coinitial subset, we may apply the construction following \cref{thm:reverse} with any strictly decreasing coinitial sequence in $A$. We extend the construction for $\omega^*$ to a reversed limit ordinal.

\medskip
\setcounter{proofstep}{0}
\proofstep{step:main:reduction}{Reduction to the reverse of a limit ordinal.}

Choose a strictly decreasing coinitial sequence $(a_\alpha)_{\alpha<\lambda}$ in $A$. Indeed, as long as the points already chosen are not coinitial, we can choose a point of $A$ strictly preceding all of them. Since the chosen points are pairwise distinct, this process must terminate before reaching an ordinal of cardinality greater than $|A|$. Moreover, if the resulting coinitial sequence had a last term, this term would be the first element of $S$. Thus $\lambda$ is a nonzero limit ordinal.

For each $t\in S$, let $\alpha(t)$ be the least ordinal $\alpha<\lambda$ such that $a_\alpha\leq t$. Put
$$
B_\alpha=\{t\in S:\alpha(t)=\alpha\}\qquad(\alpha<\lambda).
$$
Since $\alpha(t)$ is nonincreasing in $t$ and $\alpha(a_\alpha)=\alpha$, these sets partition $S$ into convex blocks, each with first element $a_\alpha$. Their order is $\lambda^*$, the reverse of $\lambda$.

By \cref{prop:blocks}, it therefore suffices to give a strategy on $\lambda^*$ under which every hat assignment admits a unique compatible guess sequence and exactly one prisoner guesses incorrectly. Indeed, if the incorrect guess occurs at $\alpha$ in the game on $\lambda^*$, then it occurs at $a_\alpha\in A$ in the original game.

\medskip
\proofstep{step:main:strategy}{Construction of the strategy on $\lambda^*$.}

We adapt the strategy for backwards well-ordered subsets of $\R$ in \cite{HegedusKovacs2026}, using the same simplification as in \cref{thm:reverse}. It suffices to communicate the sum of the discrepancies.

We use the usual order when comparing ordinals. Thus the prisoner at $\alpha$ hears the guesses at $\beta>\alpha$ and sees the hats at $\beta<\alpha$. In particular, $\mathbf{M}^\alpha$ has entries $g_\beta$ for $\beta\geq\alpha$ and $c_\beta$ for $\beta<\alpha$.

By \cref{thm:functional} and the choice of the abelian colour group $G$ in \cref{sec:blocks}, we have a separating sum $Q:G^\lambda\to G$ for the order $\lambda^*$. Fix $\varepsilon\in G\setminus\{0\}$.

We call a set of the form $[\gamma,\lambda)=\{\beta<\lambda:\beta\geq\gamma\}$, where $\gamma<\lambda$, a \emph{tail} of $\lambda$. We say that two sequences are equivalent if they agree on some tail of $\lambda$.

As in \cref{thm:reverse}, we choose a representative of each equivalence class and denote the representative of the class of $\mathbf{x}$ by $r(\mathbf{x})$. Every prisoner obtains the same representative $\mathbf{r}=r(\mathbf{g})$ by completing his mixed sequence arbitrarily. Indeed, any such completion by the prisoner at $\alpha$ agrees with $\mathbf{g}$ on the tail $[\alpha+1,\lambda)$, which is nonempty since $\lambda$ is a limit ordinal. We shall call a guess $g_\alpha\neq r_\alpha$ a \emph{deviation} from the representative.

The indices of the discrepancies between a sequence and its representative are bounded in $\lambda$, even when there are infinitely many of them.

Partition $\lambda$ into two cofinal sets $E_0,E_1$. For instance, writing each ordinal as $\delta+n$, where $\delta$ is zero or a limit ordinal and $n\in\N$, we may put $\delta+n\in E_i$ when $n\equiv i\pmod{2}$. Given a sequence $\mathbf{d}$ vanishing on a tail of $\lambda$, put $q=Q(\mathbf{d})$ and let
$$
(i,u)=
\begin{cases}
(0,\varepsilon),& q=0,\\
(1,q),& q\neq0.
\end{cases}
$$
Let $h$ be the least member of $E_i$ strictly larger than every member of $\supp(\mathbf{d})$. As in \cref{thm:reverse}, the hint is the guess $r_h+u$, and its position distinguishes the zero sum from a nonzero sum.

The strategy for the prisoner at $\alpha$ is as follows.
\begin{itemize}
    \item \emph{No deviation is heard.} Calculate $(h,u)$ from the sequence which agrees with $\mathbf{c}-\mathbf{r}$ at indices $\beta<\alpha$ and is zero elsewhere. Guess $r_\alpha$ if $\alpha>h$, give the hint $r_\alpha+u$ if $\alpha=h$, and give an alarm by guessing $r_\alpha+\varepsilon$ if $\alpha<h$.

    \item \emph{There is a first heard deviation.} Let $h$ be the largest index $\beta>\alpha$ such that $g_\beta\neq r_\beta$. Put $u=g_h-r_h$ and take $q=0$ if $h\in E_0$ and $q=u$ otherwise. Guess the unique $g_\alpha$ satisfying
    \begin{equation}\label{eq:ordinal-checksum}
        Q(\mathbf{M}^\alpha-\mathbf{r})=q+u.
    \end{equation}
    Uniqueness follows from \cref{eq:groupsum}.

    \item \emph{Deviations are heard, but there is no first one.} Guess $r_\alpha$.
\end{itemize}

The third case is impossible on $\omega^*$, where only finitely many deviations can occur. On $\lambda^*$ the third rule will exclude any compatible play with a nonempty set of deviations having no first member.

\medskip
\proofstep{step:main:existence}{Existence of a compatible guess sequence.}

Fix a hat sequence $\mathbf{c}$, put $\mathbf{r}=r(\mathbf{c})$ and calculate $(h,u)$ from $\mathbf{c}-\mathbf{r}$. We claim that the guess sequence given by
$$
g_h=c_h+u,\qquad g_\alpha=c_\alpha\quad(\alpha\neq h)
$$
is compatible.

Indeed, since $\mathbf{g}$ and $\mathbf{c}$ differ at only one position, every prisoner obtains the same representative $\mathbf{r}=r(\mathbf{c})$. Furthermore, by the choice of $h$, we have $c_\alpha=r_\alpha$ for every $\alpha\geq h$.

For $\alpha\geq h$, the prisoner at $\alpha$ hears no deviation and sees all the discrepancies between $\mathbf{c}$ and $\mathbf{r}$. Thus he calculates the same pair $(h,u)$. If $\alpha>h$, he guesses $r_\alpha=c_\alpha$, while the prisoner at $h$ gives the hint $r_h+u=c_h+u$.

For $\alpha<h$, the first heard deviation occurs at $h$. The prisoner therefore recovers $q=Q(\mathbf{c}-\mathbf{r})$. Since $\mathbf{M}^\alpha=\mathbf{g}$, we have
$$
Q(\mathbf{M}^\alpha-\mathbf{r})
=Q(\mathbf{c}-\mathbf{r})+u
=q+u.
$$
Hence the required guess in \cref{eq:ordinal-checksum} is $c_\alpha$.

Thus the proposed guess sequence is compatible and the only incorrect guess occurs at $h$.

\medskip
\proofstep{step:main:uniqueness}{Uniqueness of the compatible guess sequence.}

We first show that in every compatible play there is a first deviation from the representative and that this deviation is precisely the hint prescribed in \cref{step:main:existence}. Once the hint is determined, separation will give uniqueness of all the remaining guesses.

Let $\mathbf{g}$ be any compatible guess sequence for $\mathbf{c}$, put $\mathbf{r}=r(\mathbf{g})$ and consider
$$
D=\{\alpha<\lambda:g_\alpha\neq r_\alpha\}.
$$

\smallskip
\noindent\emph{Claim 1. The set $D$ has a largest member.}

Indeed, if $D$ were empty, the prisoner at $0$ would hear no deviation and would necessarily give either a hint or an alarm, giving contradiction.

Suppose that $D$ is nonempty but has no largest member. Then every prisoner at an index $\alpha\in D$ hears deviations without hearing a first one. By the third rule, each such prisoner guesses $r_\alpha$, contradicting the definition of $D$.

\smallskip
\noindent\emph{Claim 2. We have $\mathbf{r}=r(\mathbf{c})$, and the first deviation is the hint prescribed in \cref{step:main:existence}.}

Let $k=\max (D)$. We first show that
$$
c_\alpha=r_\alpha\qquad(\alpha\geq k).
$$
Indeed, suppose that $c_\alpha\neq r_\alpha$ for some $\alpha\geq k$. Since $\lambda$ is a limit ordinal, $\alpha+1<\lambda$. The prisoner at $\alpha+1$ hears no deviation and sees the discrepancy at $\alpha$. The hinting index he calculates is therefore at least $\alpha+1$, so he gives either a hint or an alarm. In either case, $g_{\alpha+1}\neq r_{\alpha+1}$, contradicting the maximality of $k$.

Consequently, $\mathbf{c}$ and $\mathbf{r}$ agree on a tail of $\lambda$, giving $\mathbf{r}=r(\mathbf{c})$. Moreover, all prisoners at indices $\alpha\geq k$ hear no deviation and see all the discrepancies between $\mathbf{c}$ and $\mathbf{r}$. They therefore calculate the same pair $(h,u)$ as in \cref{step:main:existence}.

If $k>h$, the prisoner at $k$ would guess $r_k$, contradicting $k\in D$. If $k<h$, the prisoner at $h$ would give the hint, contradicting the maximality of $k$. Hence $k=h$, and the hint itself is uniquely determined, proving the claim.

\smallskip
It remains to show that the guesses at indices $\alpha<h$ are also uniquely determined. Let $\mathbf{g}$ and $\mathbf{g}'$ be two compatible guess sequences for $\mathbf{c}$. By the two claims, they have the same representative and agree at every index $\alpha\geq h$.

For every $\alpha<h$, the prisoner at $\alpha$ hears the same first deviation in both plays and therefore obtains the same values of $q$ and $u$. Subtracting the two equations in \cref{eq:ordinal-checksum} gives
$$
Q\bigl((\mathbf{g}-\mathbf{g}')_{\leq_{\lambda^*}\alpha}\bigr)=0.
$$
Here we truncate in the order $\lambda^*$, retaining the indices $\beta\geq\alpha$ in the usual ordinal order. The equality also holds for $\alpha\geq h$ by agreement there. Separation now gives $\mathbf{g}=\mathbf{g}'$.

This completes the construction on $\lambda^*$. By \cref{step:main:reduction}, the induced strategy on $S$ has a unique compatible guess sequence for every hat assignment, and the unique incorrect guess occurs at $a_h\in A$.
\end{proof}

\begin{Rem}
When $S$ has no first element, we can also arrange that everyone guesses correctly on any one prescribed hat assignment, while retaining the bound of one incorrect guess and the restriction on its position.

As in \cref{rem:perfect-reverse}, it suffices to change the rule of the last prisoner in the game on $\lambda^*$. Take $0\in E_0$ and choose the sequence of block sums of the prescribed assignment as the representative of its class. On $\lambda^*$ the hint occurs at $0$ precisely when the sequence of block sums is a representative. If the prisoner at $0$ hears no deviation, let him guess $r_0$ instead of giving the hint. Since nobody hears this guess, existence and uniqueness are preserved. The assertion follows from \cref{prop:blocks}.
\end{Rem}

\subsection{Where can the incorrect guess occur?}

The proof of \cref{thm:main} confines the error to a coinitial sequence in $A$. We can also make every point of $A$ a possible error position.

\begin{Cor} \label{cor:location}
Let $S$ be a nonempty linearly ordered set without a first element, let $|C|\geq2$, and let $A\subseteq S$ be coinitial. There is a strategy under which every hat assignment admits a unique compatible guess sequence and exactly one guess is incorrect. As the hats vary, the set of possible positions of this incorrect guess is precisely $A$.
\end{Cor}

\begin{proof}
Use the blocks $B_\alpha$ and the strategy on $\lambda^*$ from the proof of \cref{thm:main}, with $r(\mathbf{0})=\mathbf{0}$ and $E_0,E_1$ given by parity. We move the error within the hinting block without changing the sum of its guesses.

Fix $B_\alpha$. As in \cref{prop:blocks}, everyone in the block can compute the prescribed block guess $b$ and the hint increment $u$ from the other blocks, taking $u=0$ unless the rule calls for a hint. Let $p$ be the greatest member of
$$
\{s\in A\cap B_\alpha:c_s\neq0\},
$$
or $a_\alpha$ if there is no greatest member. A prisoner at $t\in B_\alpha$ need only decide whether $t<p$. This holds precisely when the part of this set strictly after $t$ has a greatest member, which he can determine from the visible hats.

With the separating sum $Q_\alpha$ on $B_\alpha$, require
$$
Q_\alpha(\mathbf{M}^t|_{B_\alpha})=
\begin{cases}
        b-u,&t<p,\\
        b,&t\geq p.
\end{cases}
$$
For fixed hats and outside information, the completion contains $g_p$ exactly when $t\geq p$. Thus replacing $g_p$ by $g_p-u$ gives a bijection with the compatible sequences for the constant sum $b-u$. By \cref{lem:block}, the modified rule has a unique compatible sequence in the block and its guesses sum to $b$. Hence the bijection in \cref{prop:blocks} still holds. In the unique block play, $b-u$ is the true hat sum in every block, so the sole error is at $p$ in the hinting block.

Fix $a\in A\cap B_\alpha$. To make $B_\alpha$ give the hint, start with block hat sums $d_\beta=\varepsilon$ for $\beta<\alpha$ and zero otherwise. By \cref{eq:groupsum}, adjust $d_0$ so that $Q(\mathbf{d})$ is zero for $\alpha\in E_0$ and $\varepsilon$ for $\alpha\in E_1$. No adjustment is needed for $\alpha=0,1$. Thus $\alpha$ is still the least ordinal strictly above every index in the support. Since $\mathbf{d}$ vanishes on a tail, $r(\mathbf{d})=\mathbf{0}$, so the hint is at $\alpha$.

Realise the sums at the first points of the blocks, with all other hats zero. Since $d_\alpha=0$, this gives $p=a_\alpha$ in $B_\alpha$. If $a\neq a_\alpha$, change the hats at $a$ and $a_\alpha$ to $\varepsilon$ and $-\varepsilon$, respectively. This preserves the sum and gives $p=a$.
\end{proof}

\subsection{Linear guessing strategies}

\begin{Cor} \label{cor:linear}
Let $S$ be a nonempty linearly ordered set and $K$ a field. Require each guessing rule $F_t:K^{S\setminus\{t\}}\to K$ to be $K$-linear.
\begin{enumerate}
    \item If $S$ has a first element, the prisoners can guarantee at most one incorrect guess.
    \item If $S$ has no first element, there is a strategy under which every hat assignment admits a unique compatible guess sequence and only finitely many guesses are incorrect. No linear strategy can guarantee a uniform finite bound.
\end{enumerate}
\end{Cor}

\begin{proof}
The first assertion follows from \cref{lem:block} with a linear separating functional and prescribed sum zero. Suppose that $S$ has no first element.

If a linear strategy guaranteed at most $m$ errors, the map $T$ taking hats to guesses would be linear, since compatible pairs form a subspace and the guesses are unique. Every vector in
$$
W=\operatorname{im}(T-\mathrm{id})
$$
would have support of size at most $m$. Choose $\mathbf{v}\in W$ with $F=\supp(\mathbf{v})$ of maximum size. If $0\neq\mathbf{w}\in W$ vanished on $F$, then $\mathbf{v}+\mathbf{w}$ would have larger support. Hence restriction to $F$ embeds $W$ in $K^F$. In particular $W$ has a finite basis, whose supports cover all possible error positions. But these positions must be coinitial by the argument in the proof of \cref{thm:main}, and no finite subset of $S$ is coinitial.

For the construction, reduce as in \cref{sec:arbitrary-orders} to $\lambda^*$ for a nonzero limit ordinal $\lambda$. Indeed, the rule in \cref{prop:blocks} preserves linearity when the block sums are linear, and it preserves the number of errors.

Put
$$
V_\alpha=\{\mathbf{x}\in K^\lambda:x_\xi=0\text{ for }\xi\geq\alpha\}
$$
for $\alpha\leq\lambda$, using the usual order on ordinals. Choose nested bases of these spaces, adjoining the coordinate vector $\mathbf{e}_\alpha$ at step $\alpha+1$ and extending the union of the earlier bases at each limit step. On the final basis let $r$ send the coordinate vectors to zero and fix all other vectors. This projection has kernel $K^{(\lambda)}$ and preserves each $V_\alpha$. In particular, $\mathbf{x}-r(\mathbf{x})$ is always finitely supported.

Let $D$ shift coordinate $\beta$ to $\beta+1$, putting zero at $0$ and at limit ordinals. With $\mathbf{r}=r(\mathbf{g})$, prescribe
$$
\mathbf{g}=\mathbf{r}+D(\mathbf{c}-\mathbf{r}).
$$
To check that these rules use only the available information, observe that
$$
V_{\xi+2}=V_\xi\oplus K\mathbf{e}_\xi\oplus K\mathbf{e}_{\xi+1},
\qquad r(V_{\xi+2})\subseteq V_\xi.
$$
Thus $r_\xi$ depends only on guesses at indices greater than $\xi+1$. Prisoner $\alpha$ can therefore compute $r_\alpha$ from the guesses he hears. If $\alpha=\beta+1$, he can also compute $r_\beta$ and sees $c_\beta$. Completing the heard guesses by zeros makes linearity explicit.

In any compatible play $\mathbf{g}-\mathbf{r}$ is finitely supported. Since $\lambda$ is a limit ordinal, $D$ preserves support size, so $\mathbf{c}-\mathbf{r}$ is finitely supported as well. Hence $\mathbf{r}=r(\mathbf{c})$, which determines $\mathbf{g}$ uniquely. Conversely, taking $\mathbf{r}=r(\mathbf{c})$ in the guessing rule gives $r(\mathbf{g})=\mathbf{r}$ because $\mathbf{g}-\mathbf{r}$ is finitely supported. This gives compatibility and only finitely many errors.
\end{proof}

\section{Construction of the separating functional} \label{sec:algebra}

In \cref{sec:strategies} we used the separating functional both to treat an entire block as a single prisoner and to communicate the sum of a possibly infinite family of discrepancies. To prove \cref{thm:functional} we use the following form of the Disjoint Refinement Lemma, proved by Bezhanishvili and Fernández-Duque. They refer to Comfort and Negrepontis for the history of the original lemma.

\begin{Lemma}[Partition Lemma {\cite[Lemma~4.9]{BezhanishviliFernandezDuque2024}}] \label{lem:partition}
Let $\mu$ be an infinite cardinal and let $\mathcal{J}$ be a nonempty family of at most $\mu$ subsets of a set $X$, each of cardinality at least $\mu$. Then $X$ admits a partition into $\mu$ sets, each meeting every member of $\mathcal{J}$.
\end{Lemma}

Fix a field $K$ and a linearly ordered set $B$. By an interval we mean a set $(s,t]$ with $t\in B$, $s\in B\cup\{-\infty\}$ and $s<t$, where $-\infty$ is a formal point below every element of $B$. For $\mathbf{v}\in K^B$, let $\mathbf{v}_J$ agree with $\mathbf{v}$ on the interval $J$ and vanish elsewhere. The \emph{left closure} $H(\mathbf{v})$ of $\supp(\mathbf{v})$ consists of all $t\in B$ such that every interval ending at $t$ meets $\supp(\mathbf{v})$. In particular, $\supp(\mathbf{v})\subseteq H(\mathbf{v})$.

\begin{Lemma}[Left closures and truncations] \label{lem:left-closure}
For every $\mathbf{v}\in K^B$ and every interval $J$ we have $H(\mathbf{v}_J)=H(\mathbf{v})\cap J$. Moreover, the truncations $\mathbf{v}_{\le t}$ with $t\in H(\mathbf{v})$ are linearly independent.
\end{Lemma}

\begin{proof}
If $t\in J$, intersecting any interval ending at $t$ with $J$ gives another interval ending at $t$. If $t\notin J$, some interval ending at $t$ misses $J$. This proves the first assertion.

For the second statement, let $t_1<\cdots<t_n$ belong to $H(\mathbf{v})$ and put $t_0=-\infty$. Since $t_n\in H(\mathbf{v})$, there is an $r\in(t_{n-1},t_n]$ with $v_r\neq0$. Only the last truncation is nonzero at $r$, so its coefficient in any linear relation must vanish. Repeating the argument proves independence.
\end{proof}

\begin{proof}[Proof of \cref{thm:functional}]
Let $V(\mathbf{v})$ be the span of the truncations of $\mathbf{v}\in K^B$. Since $(\mathbf{v}_{\le s})_{\le t}=\mathbf{v}_{\le\min(s,t)}$, this space is closed under truncation. It contains every $\mathbf{v}_J$, since $\mathbf{v}_{(s,t]}=\mathbf{v}_{\le t}-\mathbf{v}_{\le s}$, with $\mathbf{v}_{\le-\infty}=\mathbf{0}$. Thus if $L$ vanishes on all truncations of $\mathbf{v}$, it also vanishes on all truncations of every member of $V(\mathbf{v})$.

\medskip
\setcounter{proofstep}{0}
\proofstep{step:functional:subspace}{Choosing the subspace $U$.}

We seek a subspace $U\supseteq K^{(B)}$ closed under truncation and meeting every nonzero $V(\mathbf{v})$ nontrivially. Then any counterexample to \cref{eq:detect} would yield one in $U$, so it suffices to construct $L$ there.

Fix a well-order $\prec$ of $\mathcal{P}(B)$ in nondecreasing order of cardinality. For each nonzero $\mathbf{v}$ choose the $\prec$-least $A$ such that $H(\mathbf{v})\cap I=A\cap I\neq\varnothing$ for some interval $I$. Fix such an $I$ and put $\mathbf{d}=\mathbf{v}_I$. By \cref{lem:left-closure}, we have $H(\mathbf{d})=A\cap I\neq\varnothing$, so $\mathbf{d}\neq\mathbf{0}$.

The point of choosing $A$ first is that we can recover it from $A\cap J$ for any interval $J\subseteq I$ meeting $A$. Indeed,
\begin{equation}\label{eq:first-trace}
    A=\min\nolimits_{\prec}\bigl(\{A'\subseteq B:A'\cap J=A\cap J\}\bigr),
    \qquad |A\cap J|=|A|.
\end{equation}
Any such $A'$ agrees with $H(\mathbf{v})$ on $J$, so it cannot precede $A$. In particular, $A\cap J$ itself cannot have smaller cardinality than $A$.

By Zorn's lemma choose a maximal family $\mathcal{D}$ of such generators $\mathbf{d}$ for which the sum
$$
U=K^{(B)}\oplus\bigoplus_{\mathbf{d}\in\mathcal{D}}V(\mathbf{d})
$$
is direct. Such a maximal family exists since directness can be checked on finite subfamilies and is therefore preserved under unions of chains. Retain one pair $(A,I)$ for each generator. Since $\mathbf{d}$ is its own truncation at the right endpoint of $I$, it belongs to $V(\mathbf{d})$. By directness, we have $\mathbf{d}\notin K^{(B)}$. Thus $\supp(\mathbf{d})$ is infinite, and so is $A$ since $\supp(\mathbf{d})\subseteq H(\mathbf{d})\subseteq A$.

The space $U$ is closed under truncation. For each nonzero $\mathbf{v}$ and its chosen $I$, we know that $U$ meets $V(\mathbf{v}_I)\subseteq V(\mathbf{v})$ nontrivially, since otherwise we could adjoin $\mathbf{v}_I$ to $\mathcal{D}$.

\medskip
\proofstep{step:functional:construction}{Constructing the functional $L$ on $U$.}

Fix a symbol $\ast\notin B$ and put $d_\ast=0$ for every generator. For each distinct set $A$ retained in \cref{step:functional:subspace}, apply \cref{lem:partition} with $X=A$ and $\mu=|A|$ to the family consisting of $A$ and all sets $A\cap(x,y]$ of cardinality $|A|$ with $x<y$ in $A$. There are at most $|A|$ such sets. Indexing the parts by $A\cup\{\ast\}$ gives a colouring $c_A:A\to A\cup\{\ast\}$ taking every colour on each of these sets.

Let $L$ be the finite summation on $K^{(B)}$. For each generator $\mathbf{d}$ associated with $A$, prescribe
\begin{equation}\label{eq:read-coordinate}
    L(\mathbf{d}_{\le t})=d_{c_A(t)}\qquad(t\in H(\mathbf{d})).
\end{equation}
Using the same colouring for all generators associated with $A$ allows us to read the same coordinate of several generators at once. By \cref{lem:left-closure} the indicated truncations are linearly independent. Extend them to a basis of $V(\mathbf{d})$ and assign value zero to the additional basis vectors. Directness now gives a linear functional on $U$.

\medskip
\proofstep{step:functional:separation}{Verifying separation.}

Suppose that $\mathbf{u}=\mathbf{f}+\sum_{j=1}^m\mathbf{u}^j$ is a counterexample to \cref{eq:detect} in $U$ with $m$ minimal, where $\mathbf{f}\in K^{(B)}$ and the nonzero $\mathbf{u}^j\in V(\mathbf{d}^j)$ belong to distinct summands. We have $m\geq1$, since truncation at the first nonzero entry detects any nonzero finitely supported sequence.

We claim that all the sets $H(\mathbf{u}^j)$ coincide. Indeed, if $t\in H(\mathbf{u}^i)\setminus H(\mathbf{u}^j)$, some interval ending at $t$ misses $\supp(\mathbf{u}^j)$ but meets $\supp(\mathbf{u}^i)$. Each summand is closed under restriction to intervals, so restricting $\mathbf{u}$ to this interval gives a nonzero sequence by directness. By our initial observation this would be a counterexample with fewer terms.

The common set $H$ is infinite, since no $\mathbf{u}^j$ is finitely supported. Let $F$ consist of $\supp(\mathbf{f})$ and the finitely many truncation indices used to express the $\mathbf{u}^j$. Since $F$ is finite, we can choose $x<y$ in $H$ with $F\cap(-\infty,x]=F\cap(-\infty,y]$. Thus $J=(x,y]$ misses $F$. On $J$ each of the truncations of $\mathbf{d}^j$ used above vanishes or agrees with $\mathbf{d}^j$. Hence $\mathbf{u}^j_J=a_j\mathbf{d}^j_J$ for some $a_j\in K$. Since $y\in H$, the interval $J$ meets $\supp(\mathbf{u}^j)$, so $a_j\neq0$.

Let $(A_j,I_j)$ be the pair associated with $\mathbf{d}^j$. Since $\supp(\mathbf{u}^j)\subseteq\supp(\mathbf{d}^j)$, we have $H\subseteq H(\mathbf{d}^j)\subseteq I_j$, so $J\subseteq I_j$. By \cref{lem:left-closure} and $a_j\neq0$,
$$
H\cap J=H(\mathbf{u}^j_J)=H(\mathbf{d}^j_J)=A_j\cap J.
$$
Thus by \cref{eq:first-trace} all the $A_j$ coincide, being the $\prec$-least set agreeing with $H$ on $J$. Denote this set by $A$.

Since $x,y\in H\subseteq H(\mathbf{d}^j)=A\cap I_j$ and $|A\cap J|=|A|$ by \cref{eq:first-trace}, the colouring $c_A$ takes every colour on $A\cap J$.

For every $t\in A\cap J$, both $x$ and $t$ belong to each $H(\mathbf{d}^j)$. The difference $\mathbf{u}_{\le t}-\mathbf{u}_{\le x}$ is supported in $J$, where $\mathbf{f}$ vanishes and $\mathbf{u}^j$ agrees with $a_j\mathbf{d}^j$. Thus \cref{eq:read-coordinate} gives
$$
0=L(\mathbf{u}_{\le t})-L(\mathbf{u}_{\le x})
=\sum_{j=1}^m a_j\bigl(d^j_{c_A(t)}-d^j_{c_A(x)}\bigr).
$$
As $t$ ranges over $A\cap J$, the colour $c_A(t)$ ranges over all of $A\cup\{\ast\}$. Hence $\sum_{j=1}^m a_jd^j_z$ is constant on $A\cup\{\ast\}$, and its value at $\ast$ is zero. Since all the $\mathbf{d}^j$ are supported in $A$, we obtain $\sum_{j=1}^m a_j\mathbf{d}^j=\mathbf{0}$, contradicting directness.

By \cref{step:functional:subspace}, any linear extension of $L$ to $K^B$ therefore satisfies \cref{eq:detect}.
\end{proof}

Finally, return briefly to the binary game on $[0,1]$. Taking $B=(0,1]$ and $K=\F_2$ in \cref{thm:functional} gives a separating parity function. In the classical inductive argument, a first incorrect guess after the initial announcement would contradict the guessing rule of the corresponding prisoner. On $(0,1]$ a proposed sequence of guesses may have errors but no first error. Even then, if the first prisoner announces $P(\mathbf{c}^*)$, \cref{eq:parity} gives a later prisoner whose completed sequence on $(0,1]$ has the wrong parity. In this sense, separation takes the place of induction.

\section*{Acknowledgements}

We thank Péter Mazug for many enjoyable and insightful discussions dating back to our first explorations of these questions.

This paper is part of an ongoing collaboration with Benedek Kovács, who is currently reviewing and revising the manuscript. A jointly authored version is planned once this process is complete. Dániel Hegedűs takes sole responsibility for the present version, including the mathematical claims, proofs, references and final text.

\section*{AI declaration}

OpenAI's GPT-6 Astra provided the original proof of \cref{thm:functional}, starting from the separation criterion for the binary game on $[0,1]$ formulated in our earlier paper \cite[Remark~3.10]{HegedusKovacs2026}. However, the original proofs and manuscripts produced by Astra were extremely difficult to read, barely comprehensible and unintuitively structured. Substantial human effort went into simplifying the arguments, restructuring the manuscript and adding explanations and examples.

Human contributions to the mathematics included the following.

\begin{itemize}
    \item Formulating and proving \cref{thm:perfect-or-none} and \cref{prop:all-extensions}.
    
    \item Proposing to lift a strategy on a backwards well-ordered family of convex blocks to the original standing set, similarly as in \cref{prop:blocks}.
    
    \item Simplifying the hinting strategy of \cite[Theorem~3.3]{HegedusKovacs2026} by communicating only the sum of the discrepancies, and adapting the method of distinguishing zero and nonzero sums from \cite[Theorem~4.5]{HegedusKovacs2026} to the one-way visibility game.
    
    \item Identifying \cref{lem:partition} and the notion of left-closure as a way to simplify the proof of \cref{thm:functional}.
    
    \item Recognising that \cref{thm:main} and the methods of its proof extend from subsets of the real line to arbitrary linear orders.
\end{itemize}
\smallskip

Contributions of OpenAI's GPT-6--6.3 Astra included the following.

\begin{itemize}
    \item The original proof of \cref{thm:functional}.

    \item Moving the incorrect guess within the hinting block while preserving the prescribed sum in \cref{cor:location}.
    
    \item Suggesting the maximum-support argument establishing finite-dimensionality in \cref{cor:linear}.
    
    \item Simplifying the proofs of \cref{thm:main}, \cref{cor:location} and \cref{cor:linear}.
\end{itemize}
\smallskip

OpenAI's GPT-6.3 Astra was used to check the final arguments and polish the final manuscript.

Dániel Hegedűs takes sole responsibility for the present version, including the mathematical claims, proofs, references and final text.

\printbibliography[heading=bibintoc,title={References}]

@misc{HegedusKovacs2026,
  author       = {Heged{\H{u}}s, D{\'a}niel and Kov{\'a}cs, Benedek},
  title        = {When strategies do not determine play: Infinite hat-guessing games on subsets of the reals},
  howpublished = {{arXiv} preprint},
  year         = {2026},
  doi          = {10.48550/arXiv.2611.11623}
}

@book{HardinTaylor2013,
  author       = {Hardin, Christopher S. and Taylor, Alan D.},
  title        = {The mathematics of coordinated inference: A study of generalized hat problems},
  series       = {Developments in Mathematics},
  volume       = {33},
  publisher    = {Springer International Publishing},
  location     = {Cham},
  year         = {2013},
  isbn         = {978-3-319-01332-9},
  doi          = {10.1007/978-3-319-01333-6}
}

@inproceedings{Glivicky2018,
  author       = {Glivick{\'y}, Petr},
  title        = {A note on the problem of prisoners and hats},
  booktitle    = {Proceedings of the 17th Conference on Applied Mathematics ({APLIMAT} 2018)},
  publisher    = {Slovak University of Technology in Bratislava, Spektrum STU},
  location     = {Bratislava},
  year         = {2018},
  pages        = {402--411},
  eprinttype   = {arxiv},
  eprint       = {1801.01184}
}

@article{Shizuma2025,
  author       = {Shizuma, Souji},
  title        = {A general theorem for non-simultaneous hat-guessing puzzles},
  journaltitle = {Zeitschrift f{\"u}r Mathematische Logik und Grundlagen der Mathematik},
  volume       = {72},
  year         = {2026},
  pages        = {715--732},
  doi          = {10.60866/CAM.402}
}

@incollection{GeschkeLubarskyRahn2015,
  author       = {Geschke, Stefan and Lubarsky, Robert and Rahn, Mona},
  title        = {Choice and the hat game},
  booktitle    = {Infinitary Combinatorics in Set Theory and Its Applications},
  editor       = {Usuba, Toshimichi},
  series       = {{RIMS} K{\^o}ky{\^u}roku},
  volume       = {1949},
  publisher    = {Research Institute for Mathematical Sciences, Kyoto University},
  location     = {Kyoto},
  year         = {2015},
  pages        = {34--44},
  url          = {https://www.kurims.kyoto-u.ac.jp/~kyodo/kokyuroku/contents/pdf/1949-04.pdf}
}

@article{KadaShizuma2020,
  author       = {Kada, Masaru and Shizuma, Souji},
  title        = {Strategic equivalence among hat puzzles of various protocols with many colors},
  journaltitle = {Mathematical Logic Quarterly},
  volume       = {66},
  number       = {3},
  year         = {2020},
  pages        = {295--299},
  doi          = {10.1002/malq.201900069}
}

@book{Rosenstein1982,
  author       = {Rosenstein, Joseph G.},
  title        = {Linear orderings},
  series       = {Pure and Applied Mathematics},
  volume       = {98},
  publisher    = {Academic Press},
  location     = {New York},
  year         = {1982},
  isbn         = {978-0-12-597680-0},
  url          = {https://shop.elsevier.com/books/linear-orderings/rosenstein/978-0-12-597680-0}
}

@article{Specker1950,
  author       = {Specker, Ernst},
  title        = {Additive {Gruppen} von {Folgen} ganzer {Zahlen}},
  journaltitle = {Portugaliae Mathematica},
  volume       = {9},
  year         = {1950},
  pages        = {131--140}
}

@article{BezhanishviliFernandezDuque2024,
  author       = {Bezhanishvili, Guram and Fern{\'a}ndez-Duque, David},
  title        = {The {Baire} closure and its logic},
  journaltitle = {The Journal of Symbolic Logic},
  volume       = {89},
  number       = {1},
  year         = {2024},
  pages        = {27--49},
  doi          = {10.1017/jsl.2024.1}
}

\end{document}